\documentclass[a4paper,11pt]{amsart}

\usepackage{amsmath,amsthm,amsfonts,amssymb,mathrsfs, mathtools}
\usepackage{enumerate}
\usepackage[colorlinks=true, linkcolor=blue, citecolor=magenta, menucolor=black]{hyperref}
\usepackage[demo]{graphicx}
\usepackage[up]{caption}
\usepackage{subcaption}
\usepackage{pgf,tikz}
\usepackage[toc,page]{appendix}
\usetikzlibrary{arrows}
\usetikzlibrary{patterns}
\usepackage{color}

\numberwithin{equation}{section}
\theoremstyle{plain}

\theoremstyle{definition}

\newtheorem*{defn*}{Definition}

\newcommand{\N}{\mathbb{N}}

\newcommand{\C}{\mathbb{C}}
\newcommand{\Z}{\mathbb{Z}}

\newcommand{\GL}{\operatorname{GL}}

\newcommand{\Aff}{\operatorname{Aff}}

\allowdisplaybreaks

\theoremstyle{plain}
\newtheorem{main}{Theorem}

\newtheorem{theorem}{Theorem}[section]
\newtheorem{lemma}[theorem]{Lemma}
\newtheorem{proposition}[theorem]{Proposition}
\newtheorem{corollary}[theorem]{Corollary}
\theoremstyle{definition}
\newtheorem{remark}[theorem]{Remark}

\newcommand{\Ftwo}{\mathbb F_2}
\newcommand{\EL}{\operatorname{EL}}
\newcommand{\Mat}{\operatorname{M}}
\newcommand{\Fs}{\mathcal F_{\mathrm s}}
\newcommand{\vN}{\mathrm L}
\newcommand{\bten}{\mathbin{\overline\otimes}}
\newcommand{\Rpos}{\mathbb R_{>0}}
\newcommand{\II}{\mathrm{II}_1}

\title[Property~(T) groups and direct product decompositions]{Property~(T) groups with arbitrarily long
direct product decompositions}
\author{Ionu\c{t} Chifan}
\author{Daniel Drimbe}
\author{Adrian Ioana}
\address{14 MacLean Hall, Department of Mathematics, The University of Iowa, Iowa City, Iowa, 52242, USA}
\email{ionut-chifan@uiowa.edu}
\email{daniel-drimbe@uiowa.edu}
\address{9500 Gilman Drive \#0112, Department of Mathematics, University of California San Diego, La Jolla, California, 92093, USA}
\email{aioana@ucsd.edu}

\begin{document}

\begin{abstract}
We give two constructions of countable icc property~\textup{(T)} groups
whose direct product decompositions have unbounded length. Consequently,
we answer Popa's question on the tensor decomposition length of
property~\textup{(T)} group factors in the negative. For each group $G$
obtained by these constructions, we also show that the one-sided
fundamental semigroup $\Fs(\vN(G))$ equals $\mathbb R_{>0}$.
This disproves a conjecture from \cite{CIOS26b} asserting that
$\Fs(\vN(K))=\mathbb N$ for every icc property~\textup{(T)} group $K$.

Both constructions use elementary matrix groups over finitely generated rings and the property~\textup{(T)} theorem of Ershov and Jaikin-Zapirain. The first is based on a Leavitt algebra over $\Ftwo$, while the second uses Meier's construction of a finitely generated group isomorphic to its direct square.

\end{abstract}
\maketitle

\section{Introduction}

Motivated by the rigidity phenomena exhibited by property~(T) factors, Popa asked in \cite[p.~9]{Po13} whether the von Neumann algebra of each icc property~(T) group has a finite bound on the length of its tensor product decompositions. More precisely, given an icc property~(T) group $G$, does there exist an integer $k\geq 1$ such that every tensor product decomposition
\begin{equation*}
\vN(G)=N_1\bten N_2\bten\cdots\bten N_n
\end{equation*}
into $\mathrm{II}_1$ factors satisfies $n\leq k$? This question is also recorded in Peterson's list of open
problems \cite[Problem~S.4]{Pe26}, which additionally
mentions the corresponding group-theoretic question:
\emph{must there be a bound on the number of nontrivial factors
in direct product decompositions of a fixed icc
property~(T) group?}

Without the property~(T) hypothesis, related phenomena
have long been known. Meier \cite{Me82} constructed
a finitely generated group isomorphic to its direct square.
Isono and Marrakchi \cite[Proposition~9.8]{IM22} showed
that Meier's group is icc and non-inner amenable, so its
group von Neumann algebra is a full $\mathrm{II}_1$ factor
isomorphic to its tensor square. Theorem~\ref{thm:direct-square} gives a property~(T) counterpart of Meier's example.

In this note, we give negative answers to both the
operator-algebraic and group-theoretic questions.
We construct icc property~(T) groups admitting
arbitrarily long direct product decompositions into
infinite groups. Their group von Neumann algebras therefore
admit arbitrarily long tensor product decompositions
into $\mathrm{II}_1$ factors. Moreover, we show that the
one-sided fundamental semigroup \cite{Io11} of a property~(T) group
factor can be as large as possible, namely
$\mathbb R_{>0}$. This disproves a conjecture formulated in
\cite{CIOS26b}; see also \cite{AMACK25}.

The algebraic input consists of three finitely generated unital rings
$A$, $R$, and $S$ satisfying
\begin{equation}\label{eq:ring-patterns}
 A\times A\hookrightarrow A,\qquad
 R\cong A\times R,\qquad S\cong S\times S.
\end{equation}
The first map is a proper unital embedding, and the other two maps are
unital ring isomorphisms. The direct product splittings arise from
decompositions of the identity into central idempotents.
Here $A$ is a Leavitt algebra, $R$ is a
five-generator subring of $A^{\mathbb N_0}$, and $S$ is obtained from
Meier's group. The three constructions are given in
Sections~\ref{sec:ring-square}, \ref{sec:long-products}, and~\ref{sec:direct-square}, respectively.

The passage to groups is functorial: $\EL_3$ preserves embeddings and
finite direct products. The theorem of Ershov and Jaikin-Zapirain
\cite[Theorem~1.1]{EJ10} states that $\EL_3(B)$ has property~(T)
for every finitely generated unital ring $B$. This is the
property~(T) input in all our constructions. We verify that $\EL_3(A)$ and
$\EL_3(R)$ are icc; for $S$, we obtain an icc group by taking the
central quotient of $\EL_3(S)$. Thus the relations in
\eqref{eq:ring-patterns} lead directly to the group-theoretic results below.
For related constructions using elementary groups over finitely generated
rings, see Kassabov \cite{Ka07} and Kassabov--Nikolov
\cite[Section~4.1]{KN06}.

All groups are discrete, and all rings are associative and unital.
Ring homomorphisms preserve the identity unless stated otherwise.
We write $\mathbb N=\{1,2,\ldots\}$ and $\mathbb N_0=\{0,1,2,\ldots\}$.
A group is \emph{icc} if every nonidentity element has an infinite conjugacy class.

Let $S$ be a unital ring. For $i,j\in \{1,2,3\}$, let
$E_{ij}\in\Mat_3(S)$ denote the matrix with $1_S$ in row $i$,
column $j$, and zeros elsewhere. For $i\ne j$ and $a\in S$, write
$
  e_{ij}(a)=I_3+aE_{ij}.
$
The elementary group $\EL_3(S)$ is the subgroup of $\GL_3(S)$
generated by these matrices:
\begin{equation}\label{eq:sl3S}
  \EL_3(S)=\langle e_{ij}(a)\; |\;  i\ne j,\ a\in S\rangle.
\end{equation}

Denote by $\Ftwo$ the field with two elements and
consider the unital Leavitt algebra \cite{Le62}
\begin{equation*}\label{eq:leavitt}
 A=L_{\Ftwo}(1,2)
  =\Ftwo\langle x_1,x_2,y_1,y_2\rangle/
  (y_i x_j-\delta_{ij}1,\ x_1y_1+x_2y_2-1),
\end{equation*}
and let $H=\EL_3(A)$.
\begin{main}\label{thm:products}
There exists a countable icc property~\textup{(T)}
group $G$ such that, for every integer $m\geq 1$,
\begin{equation}\label{eq:mainproduct}
G\cong H^m\times G,
\end{equation}
where $H=\EL_3(A)$ is an infinite icc property~\textup{(T)} group.

In particular, for every $m\geq 1$, the corresponding von Neumann algebra
admits a decomposition
\[
\vN(G)\cong\vN(H)^{\bten m}\bten\vN(G)
\]
into $m+1$ property~\textup{(T)} $\mathrm{II}_1$ factors.
\end{main}

The group $G$ is $\EL_3(R)$, where $R$ is the ring in
\eqref{eq:ring-patterns}. In particular, the same group $G$ remains
as the final direct factor for every $m$. The construction of $R$
uses the shift on a ring of sequences over $A$; see
Proposition~\ref{prop:ring-absorption}.

Our second result concerns embeddings of a factor into its amplifications.
An embedding of von Neumann algebras will always mean a normal injective
$*$-homomorphism. Let $M$ be a $\mathrm{II}_1$ factor, and let $M^t$
denote its usual $t$-amplification for $t>0$.
Following \cite[Definition~10.4]{Io11}, define the one-sided
fundamental semigroup of $M$ by
\[
\Fs(M)=\{t>0\mid\text{there is a unital embedding }M\hookrightarrow M^t\}.
\]
No additional conditions, such as finite Jones index of the image,
are imposed on these embeddings.

The ordinary fundamental group is $\mathcal F(M)=\{t>0\mid M\cong M^t\}$. Thus
$\mathcal F(M)\subseteq\Fs(M)$ and
$\mathbb N\subseteq\Fs(M)\subseteq\mathbb R_{>0}$.

Connes proved in \cite{Co80} that
$\mathcal F(\vN(G))$ is countable whenever
$G$ is an icc property~(T) group.
For the one-sided fundamental semigroup, several
classes of icc property~(T) groups $G$ with
$\Fs(\vN(G))=\mathbb N$ were obtained in
\cite{CIOS26b,AMACK25}. In
\cite{CIOS26b} it was conjectured that this equality holds for every
icc property~(T) group; see also
\cite[Conjecture~2.2]{AMACK25}.
Our next theorem disproves this conjecture by producing a
property~(T) group factor with maximal one-sided fundamental semigroup.

\begin{main}\label{thm:selfembedding}
The group $H=\EL_3(A)$ constructed above is countable, icc, and has property~\textup{(T)}.
Moreover, there exists an injective group homomorphism
$H\times H\hookrightarrow H$ with proper image.
Consequently, the group von Neumann algebra
$\vN(H)$ satisfies $\Fs(\vN(H))=\Rpos$.
\end{main}

Since the group $G$ in Theorem~\ref{thm:products}
satisfies $G\cong H\times G$, it follows that $\Fs(\vN(G))=\mathbb R_{>0}$ as well. Thus the same group $G$ provides both
arbitrarily long tensor product decompositions
and a maximal one-sided fundamental semigroup,
while its ordinary fundamental group remains countable. For any separable
property~(T) $\mathrm{II}_1$ factor $M$, only countably many $t>0$ admit
an irreducible embedding $M\hookrightarrow M^t$
\cite[Remark~10.8(1)]{Io11}. A finite-dimensional relative commutant
forces $t$ to be a finite sum of such parameters. Thus, in our examples,
for all but countably many $t>0$, every embedding $M\hookrightarrow M^t$
has an infinite-dimensional relative commutant.

The relation $R\cong A\times R$ gives Theorem~\ref{thm:products}.
The third ring relation, $S\cong S\times S$, yields a group
isomorphic to its direct square.

\begin{main}\label{thm:direct-square}
There exists a countably infinite icc property~\textup{(T)} group
$\Gamma$ such that $\Gamma\cong\Gamma\times\Gamma$.
\end{main}

Iterating this isomorphism gives
$\Gamma\cong\underbrace{\Gamma\times \cdots \times \Gamma}_{m\text{ times}}$
for every $m\geq 2$. Moreover,
$\vN(\Gamma)\cong\vN(\Gamma)\bten\vN(\Gamma)$, so
Lemma~\ref{lem:corners} gives $\Fs(\vN(\Gamma))=\Rpos$. The proof of Theorem~\ref{thm:direct-square} is given in
Section~\ref{sec:direct-square}. As an application,
Corollary~\ref{cor:nongroup-tensors} shows that, for every integer
$n\geq 2$, $\vN(\Gamma)$ admits a tensor product decomposition into $n$
$\mathrm{II}_1$ factors such that no nonempty proper subproduct is
isomorphic to a group von Neumann algebra.

\subsection*{Acknowledgements} I.~ C.~ was supported in part by NSF grants DMS-2452247 and DMS-2154367. D.~D.~  was supported in part by the NSF grant DMS-2452525 and by the Simons Foundation.   
A.~I.~ was supported in part by NSF grant DMS-2451697 and the Presidential Chair in Mathematics. He also thanks OpenAI for providing access to ChatGPT through the ChatGPT for Academic Researchers program.

\subsection*{AI statement}
The results in this note were obtained with significant
assistance from OpenAI's ChatGPT Astra 6.
In particular, ChatGPT Astra found the construction in
Subsections~\ref{Meier} and~\ref{square-ring} underlying
Theorem~\ref{(T) group iso to its square}. OpenAI's Codex
developed the five-generator construction of $R$ and the proof of
$R\cong A\times R$ in Section~\ref{sec:long-products}. It also assisted
with organizing the exposition around the three ring constructions
and the $\EL_3$ functor, proofreading the manuscript, and correcting
typographical and notational errors.

\section{From rings to elementary groups}

\subsection{Functoriality and finite products}

We record the properties of $\EL_3$ that transfer the ring constructions to groups.

\begin{lemma}[Functoriality and finite products]\label{lem:ELproduct}
\begin{enumerate}[(1)]
\item Every unital ring homomorphism $f:B\to C$ induces a group homomorphism
\[
 f_*:\EL_3(B)\to\EL_3(C),\qquad
 f_*((g_{ij}))=(f(g_{ij})).
\]
The map $f_*$ is injective if and only if $f$ is injective, and it is surjective if and only if $f$ is surjective. In particular, a proper unital ring embedding induces a proper group embedding.
\item For finitely many unital rings $B_1,\ldots,B_r$, coordinate evaluation induces an isomorphism
\[
 \EL_3\Bigl(\prod_{j=1}^r B_j\Bigr)
 \cong\prod_{j=1}^r\EL_3(B_j).
\]
\end{enumerate}
\end{lemma}

\begin{proof}
Applying $f$ entrywise preserves matrix multiplication and the identity, and sends $e_{ij}(b)$ to $e_{ij}(f(b))$. This defines $f_*$. If $f$ is injective, so is $f_*$; conversely, if $0\neq b\in\ker f$, then the nonidentity element $e_{12}(b)$ belongs to $\ker f_*$. If $f$ is surjective, every elementary generator of $\EL_3(C)$ lifts to one of $\EL_3(B)$, so $f_*$ is surjective. Conversely, every entry of a matrix in the image of $f_*$ lies in $f(B)$. Thus surjectivity of $f_*$, applied to $e_{12}(c)$ for $c\in C$, implies surjectivity of $f$.

For (2), coordinate evaluation gives an injective homomorphism into the indicated product. An elementary generator in a single factor is the image of an elementary matrix over $\prod_{j=1}^r B_j$ whose coefficient is supported in the corresponding coordinate. These elements generate the finite product, so the map is surjective.
\end{proof}

\subsection{A criterion for property~\textup{(T)} groups}

We use the following theorem in its full noncommutative generality.

\begin{theorem}[Ershov--Jaikin-Zapirain {\cite[Theorem~1.1]{EJ10}}]\label{thm.ejz}
If $S$ is a finitely generated unital ring,
then $\EL_3(S)$ has Kazhdan's property~\textup{(T)}.
\end{theorem}

More generally, $\EL_n(S)$ is defined analogously using $n\times n$
elementary matrices, and \cite[Theorem~1.1]{EJ10} gives
property~\textup{(T)} for $\EL_n(S)$ for every $n\geq 3$ under the
same hypotheses on $S$. Since we use only the case $n=3$, we omit
the general definition.

For a unital $\Ftwo$-algebra $S$, a subset generates $S$ as a
unital ring if and only if it generates $S$ as a unital
$\Ftwo$-algebra, since $\Ftwo$ is the field with two elements. Thus,
Theorem~\ref{thm.ejz} applies to every finitely generated unital
$\Ftwo$-algebra.

\begin{remark}
Suppose that $S$ is generated as a unital $\Ftwo$-algebra by a
finite set $B$. Then $\EL_3(S)$ is generated by the finite set
\[
  \{e_{ij}(b):1\leq i,j\leq 3,\ i\ne j,\ b\in B\cup\{1_S\}\}.
\]

Indeed, let $D$ be the subgroup generated by these matrices. For
pairwise distinct $i,j,k$ and $a,b\in S$, we have
\begin{equation}\label{eq:commutators}
  [e_{ij}(a),e_{jk}(b)]=e_{ik}(ab),
\end{equation}
where $[u,v]=uvu^{-1}v^{-1}$. Using \eqref{eq:commutators}, induction on $m$ gives
\[
e_{ik}(b_1\cdots b_m)\in D
\]
for every $m\geq 1$, every $b_1,\ldots,b_m\in B$, and every $i\ne k$. Also,
$e_{ik}(1_S)\in D$ by construction.

Since $B$ generates $S$ as a unital $\Ftwo$-algebra, every element
of $S$ is a finite sum of terms, each of which is either $1_S$ or
a product $b_1\cdots b_m$ of elements of $B$. The identity
$e_{ik}(a)e_{ik}(b)=e_{ik}(a+b)$ therefore gives
$e_{ik}(s)\in D$ for every $s\in S$ and all $i\ne k$.
Hence, $D=\EL_3(S)$.
\end{remark}

\subsection{The Leavitt algebra}
The defining relations of the Leavitt algebra give an isomorphism
between the free right $A$-modules $A$ and $A\oplus A$. The algebra $A$ is
infinite and simple, and its center is
\begin{equation}\label{eq:centerA}
 Z(A)=\Ftwo\,1.
\end{equation}
These are standard properties of the classical Leavitt algebra;
see \cite[Corollary~4.3]{APC11}. In graph terminology, this is the
Leavitt path algebra of the graph with one vertex and two loops.
Its simplicity follows from the usual simplicity criterion, and the
cited corollary computes its center.

Recall that a ring is \emph{finite} if its underlying set is finite.
A unital ring $B$ is \emph{directly finite} if $ab=1_B$ implies
$ba=1_B$ for all $a,b\in B$. Note that every finite unital ring is directly
finite.

\begin{lemma}\label{lem:no-finite-ring}
There is no unital homomorphism from $A$ to a nonzero directly finite ring.
Consequently, any unital ring containing a unital copy of $A$ has
no nonzero finite quotient ring.
\end{lemma}

\begin{proof}
Suppose that $\pi:A\to B$ is a unital homomorphism to a nonzero directly
finite ring $B$. Since $y_1x_1=1_A$, we have
$\pi(y_1)\pi(x_1)=1_B$. By direct finiteness of $B$, it follows
that $\pi(x_1)\pi(y_1)=1_B$. Applying $\pi$ to the relation
$x_1y_1+x_2y_2=1_A$ therefore gives $\pi(x_2y_2)=0$.
On the other hand, $y_2x_2=1_A$, so
\[
  1_B=\pi\bigl((y_2x_2)^2\bigr)
     =\pi(y_2)\,\pi(x_2y_2)\,\pi(x_2)
     =0.
\]
This contradicts the assumption that $B$ is nonzero.

Finally, let $R$ contain a unital copy of $A$. If $R$ had a
nonzero finite quotient ring $B$, the composition
$A\hookrightarrow R\twoheadrightarrow B$ would be a unital
homomorphism, contrary to the first assertion.
\end{proof}

\subsection{A criterion for icc elementary groups}
The next lemma gives a sufficient condition for $\EL_3(S)$ to be icc.

\begin{lemma}\label{lem:icc}
Let $S$ be an infinite unital $\Ftwo$-algebra. Assume that $S$ has
no nonzero finite unital ring quotient and that $Z(S)^\times=\{1\}$.
Then $\EL_3(S)$ has no nontrivial finite group quotient,
has trivial center, and is an infinite icc group.
\end{lemma}

\begin{proof}
Put $D=\EL_3(S)$, and let $\rho:D\to Q$ be a homomorphism to a finite
group. For each $i\ne j$, define
\begin{equation*}
 I_{ij}=\{a\in S\,|\,\rho(e_{ij}(a))=1\}.
\end{equation*}
In characteristic two, the permutation matrix interchanging coordinates
$i$ and $j$ is
$e_{ij}(1)e_{ji}(1)e_{ij}(1)$, and therefore belongs to $D$.
Conjugation by permutation matrices carries any root subgroup
$\{e_{ij}(a):a\in S\}$ to any other, without changing $a$. Thus,
all the $I_{ij}$ coincide with an additive subgroup $I\subseteq S$.
The homomorphism from $(S,+)$ to $Q$ given by $a\mapsto\rho(e_{12}(a))$
has kernel $I$, so the additive quotient $S/I$ is a finite group.

Note that $I$ is a two-sided ideal. Indeed, let $a\in I$ and $b\in S$ and choose pairwise distinct $i,j,k$.
By \eqref{eq:commutators},
\[
 [e_{ij}(a),e_{jk}(b)]=e_{ik}(ab),
 \qquad [e_{ki}(b),e_{ij}(a)]=e_{kj}(ba).
\]
Applying $\rho$ to these identities gives $ab,ba\in I$. If $I$ were proper, $S/I$ would be
a nonzero finite unital ring, contrary to the hypothesis. Hence
$I=S$, so $\rho(e_{ij}(a))=1$ for all $a\in S$ and $i\neq j$. This implies that $\rho$ is trivial.

Next, we prove that $D$ has trivial center. Let $g=(g_{ab})\in Z(D)$. Commutation with each $e_{ij}(1)$
implies $gE_{ij}=E_{ij}g$. This is equivalent to
\[
 g_{ai}\delta_{jb}=\delta_{ai}g_{jb}\qquad\text{for all }a,b\in\{1,2,3\}.
\]
Taking $b=j$ and $a\ne i$ shows that the off-diagonal entries in
column $i$ vanish. Taking $a=i$ and $b=j$ gives $g_{ii}=g_{jj}$.
Thus $g=cI_3$ for some $c\in S$. Commutation with every $e_{ij}(a)$ now gives
$ca=ac$ for all $a\in S$. Since $g$ is invertible, $c$ is a unit:
the diagonal entries of an inverse give both a left and a right
inverse for $c$. Therefore $c\in Z(S)^\times=\{1\}$, and $g=I_3$.

Finally, $D$ is infinite because $a\mapsto e_{12}(a)$ is injective. To show that it is icc, suppose that an element of $D$ has a finite conjugacy class. The conjugation
action on that class gives a homomorphism from $D$ to a finite
symmetric group. This homomorphism is trivial by the first part,
so the element is central and hence the identity.
\end{proof}

\begin{corollary}\label{cor:H}
The group $H=\EL_3(A)$ is finitely generated and icc, has
property~\textup{(T)}, and has no nontrivial finite quotient.
\end{corollary}

\begin{proof}
Since $A$ is finitely generated as a unital $\Ftwo$-algebra, it follows that
$H=\EL_3(A)$ is finitely generated. Theorem~\ref{thm.ejz} gives property~(T). Since $Z(A)=\Ftwo\,1$, we have $Z(A)^\times=\{1\}$. Lemmas~\ref{lem:no-finite-ring} and~\ref{lem:icc} therefore show that $H$ is icc and has no nontrivial finite quotient.
\end{proof}

\section{A ring containing a proper copy of its direct square}\label{sec:ring-square}

\subsection{The ring embedding}

Let $d_i=x_i y_i\in A$ for $i\in\{1,2\}$. These are orthogonal
idempotents satisfying $d_1+d_2=1$. The first construction is the following
ring embedding.

\begin{proposition}\label{prop:ring-square}
The map
\[
 \eta:A\times A\longrightarrow A,\qquad
 \eta(a,b)=x_1ay_1+x_2by_2,
\]
is an injective unital ring homomorphism with proper image.
\end{proposition}
\begin{proof}
The map is additive, and the relations $y_ix_j=\delta_{ij}1$ give
\[
 \eta(a,b)\eta(c,d)=x_1acy_1+x_2bdy_2=\eta(ac,bd).
\]
Moreover, $\eta(1,1)=d_1+d_2=1$. The identities
\[
 y_1\eta(a,b)x_1=a,\qquad y_2\eta(a,b)x_2=b
\]
show that $\eta$ is injective.

Every element in the image commutes with $d_1$. In contrast,
$d_1(x_1y_2)=x_1y_2$ and $(x_1y_2)d_1=0$, while $x_1y_2\neq0$
because $y_1(x_1y_2)x_2=1$. Thus the image is proper.
\end{proof}

\subsection{Consequences for elementary groups}

We now apply this embedding to elementary groups. When multiplying a
matrix by an element of $A$, we mean multiplication by the corresponding
scalar diagonal matrix, which need not be central.

\begin{proposition}\label{prop:square}
Let $H=\EL_3(A)$. For $i\in\{1,2\}$, define $\theta_i:H\to H$ by
\[
 \theta_i(g)=(1-d_i)I_3+x_i g y_i.
\]
Then $\theta_1$ and $\theta_2$ are monomorphisms with commuting images,
and the map $\Theta:H\times H\to H$ given by
\begin{equation}\label{eq:squaremap}
 \Theta(g,h)=\theta_1(g)\theta_2(h)=x_1gy_1+x_2hy_2
\end{equation}
is a monomorphism with proper image.
\end{proposition}
\begin{proof}
Applying $\eta$ entrywise and using Lemma~\ref{lem:ELproduct} gives
an injective group homomorphism
\[
 H\times H\cong\EL_3(A\times A)\hookrightarrow\EL_3(A)=H,
\]
which is precisely $\Theta$ and has proper image by the same lemma. Since $\theta_1(g)=\Theta(g,I_3)$ and
$\theta_2(h)=\Theta(I_3,h)$, both maps are injective and their images
commute.
\end{proof}

\begin{remark}
Iterating Proposition~\ref{prop:square} yields embeddings
\[
 \underbrace{H\times\cdots\times H}_{k\text{ times}}\hookrightarrow H
\]
for every integer $k\geq1$.
\end{remark}

\subsection{One-sided fundamental semigroup}

\begin{lemma}\label{lem:corners}
Let $M$ be a $\II$ factor. Suppose that there exists a unital
embedding $M\bten N\hookrightarrow M$ for some $\II$ factor $N$.
Then $\Fs(M)=\Rpos$.
\end{lemma}
\begin{proof}
Fix $t>0$. Amplifying the given embedding gives a unital embedding
\[
 M\bten N^t\cong(M\bten N)^t\hookrightarrow M^t.
\]
Restricting to $M\bten\C1_{N^t}$ gives a unital embedding
$M\hookrightarrow M^t$. Since $t>0$ is arbitrary, $\Fs(M)=\Rpos$.
\end{proof}

\begin{proof}[Proof of Theorem~\ref{thm:selfembedding}]
Corollary~\ref{cor:H} gives the first assertion, and
Proposition~\ref{prop:square} provides the required monomorphism.
The induced unital embedding
$\vN(H)\bten\vN(H)\hookrightarrow\vN(H)$ and Lemma~\ref{lem:corners}
give $\Fs(\vN(H))=\Rpos$.
\end{proof}


\section{A ring absorbing the Leavitt algebra}\label{sec:long-products}

\subsection{A finitely generated ring absorbing a direct factor}

We construct a finitely generated unital $\Ftwo$-algebra $R$ satisfying
$R\cong A\times R$. Work in the product ring
\[
 \mathcal P=A^{\mathbb N_0},\qquad \mathbb N_0=\{0,1,2,\ldots\},
\]
and let $\Delta:A\to\mathcal P$ be the diagonal embedding.
For $n\geq0$, put $p_n=x_1^ny_1^n\in A$, so that $p_0=1_A$, and define
\[
 E=(p_n)_{n\geq0}\in\mathcal P.
\]
Let $R\subseteq\mathcal P$ be the unital $\Ftwo$-subalgebra generated by
\begin{equation}\label{eq:Rgenerators}
 \Delta(x_1),\quad\Delta(x_2),\quad
 \Delta(y_1),\quad\Delta(y_2),\quad E.
\end{equation}
In particular, $\Delta(A)\subseteq R$.

\begin{proposition}\label{prop:ring-absorption}
The ring $R$ is a countable, finitely generated unital $\Ftwo$-algebra
containing a unital copy of $A$. It has no nonzero finite quotient ring,
and $Z(R)^\times=\{1_R\}$. Moreover, the coordinate-splitting map
\begin{equation}\label{eq:Rproduct}
 \Phi:R\longrightarrow A\times R,\qquad
 \Phi((r_n)_{n\geq0})=\bigl(r_0,(r_{n+1})_{n\geq0}\bigr),
\end{equation}
is a unital ring isomorphism.
\end{proposition}

\begin{proof}
The finite generation and countability of $R$ follow from its definition.
The map $\Delta$ gives a unital embedding of $A$ into $R$, so
Lemma~\ref{lem:no-finite-ring} implies that $R$ has no nonzero finite quotient ring.
If $c=(c_n)_{n\geq0}\in Z(R)^\times$, then each $c_n$ is a central unit in $A$,
since the coordinate maps $R\to A$ are surjective. By \eqref{eq:centerA},
$c_n=1_A$ for every $n$, and hence $c=1_R$.

Let $\sigma:\mathcal P\to\mathcal P$ be the shift
$\sigma((r_n)_{n\geq0})=(r_{n+1})_{n\geq0}$. It fixes every diagonal element, and
\[
 \sigma(E)=\Delta(x_1)E\Delta(y_1),
\]
so $\sigma(R)\subseteq R$. Conversely, the relation $y_1x_1=1_A$ gives
\[
 E=\Delta(y_1)\sigma(E)\Delta(x_1).
\]
Since $\sigma(R)$ contains $\Delta(A)$, it therefore contains all the generators of $R$.
Thus $\sigma(R)=R$.

Set $z_0=(1_A,0,0,\ldots)\in\mathcal P$. The relations $y_2x_2=1_A$
and $y_2x_1=0$ give
\[
 z_0=\Delta(y_2)E\Delta(x_2)\in R.
\]
Hence $z_0$ is a central idempotent of $R$ and
$z_0R=z_0\Delta(A)\cong A$. The kernel of $\sigma|_R$ is exactly $z_0R$.
The map $\Phi$ in \eqref{eq:Rproduct} is a unital ring homomorphism and is injective,
since its two components together record every coordinate.
To prove surjectivity, let $a\in A$ and $r\in R$. Choose $s\in R$ with
$\sigma(s)=r$. Then
\[
 \Phi\bigl(s+z_0\Delta(a-s_0)\bigr)=(a,r).
\]
This proves the assertion.
\end{proof}

\subsection{Consequences for elementary groups}

\begin{proposition}\label{prop:Gicc}
The group $G=\EL_3(R)$ is finitely generated and icc, has
property~\textup{(T)}, and has no nontrivial finite quotient.
\end{proposition}

\begin{proof}
The finite generation of $R$ and Theorem~\ref{thm.ejz} imply that $G$ has
property~(T), and hence is finitely generated. Since $R$ contains a copy of $A$,
it is infinite. Proposition~\ref{prop:ring-absorption} verifies the remaining
hypotheses of Lemma~\ref{lem:icc}, which gives the conclusion.
\end{proof}

\begin{proof}[Proof of Theorem~\ref{thm:products}]
Let $G=\EL_3(R)$ and $H=\EL_3(A)$. By Proposition~\ref{prop:ring-absorption}
and Lemma~\ref{lem:ELproduct}, we have
\begin{equation}\label{eq:Gblockproduct}
 G=\EL_3(R)\cong\EL_3(A\times R)
 \cong H\times G.
\end{equation}
Iterating this isomorphism gives $G\cong H^m\times G$ for every integer $m\geq1$.
By Corollary~\ref{cor:H} and Proposition~\ref{prop:Gicc}, both $H$ and $G$ are
infinite, icc, and have property~(T). They are countable because $A$ and $R$ are countable.

Finally, for countable groups $D_1,D_2$, there is a canonical trace-preserving isomorphism
\[
 \vN(D_1\times D_2)\cong\vN(D_1)\bten\vN(D_2).
\]
Thus $\vN(G)\cong\vN(H)^{\bten m}\bten\vN(G)$ for every $m\geq1$,
which proves the tensor product decomposition assertion.
\end{proof}

We conclude this section with two immediate corollaries, which give negative answers to the questions in \cite[p.~9]{Po13} and \cite[Problem~S.4]{Pe26} and disprove the conjecture in \cite{CIOS26b}.

\begin{corollary}\label{cor:Popa}
There exists an icc property~\textup{(T)} group whose group von Neumann algebra admits diffuse tensor product decompositions of arbitrarily large length.
Specifically, the group $G$ constructed above has the
following property: for every integer $k\geq2$, it is a direct
product of $k$ infinite icc property~\textup{(T)} groups, and
$\vN(G)$ is a tensor product of $k$ property~\textup{(T)} $\II$
factors. Thus, both the operator-algebraic and group-theoretic questions discussed above have negative answers.
\end{corollary}
\begin{proof}
Take $m=k-1$ in Theorem~\ref{thm:products}.
\end{proof}

\begin{corollary}
The group $G$ from Theorem~\ref{thm:products} satisfies
$\Fs(\vN(G))=\Rpos$.
\end{corollary}
\begin{proof}
Write $\vN(G)\cong\vN(H)\bten\vN(G)$. By Theorem~\ref{thm:selfembedding},
for each $t>0$ there is a unital embedding $\vN(H)\hookrightarrow\vN(H)^t$.
Tensoring with the identity on $\vN(G)$ gives a unital embedding
\[
 \vN(G)\cong\vN(H)\bten\vN(G)
 \hookrightarrow\vN(H)^t\bten\vN(G)
 \cong\vN(G)^t.
\]
Hence $t\in\Fs(\vN(G))$. Since $t>0$ was arbitrary, the conclusion follows.
\end{proof}

\section{A finitely generated ring isomorphic to its direct square}\label{sec:direct-square}

The preceding section realizes $R\cong A\times R$ by separating the
initial coordinate from the remaining sequence. We now construct a
finitely generated ring $S$ for which splitting the even and odd
coordinates gives $S\cong S\times S$. Applying $\EL_3$ and then taking
a central quotient will prove Theorem~\ref{thm:direct-square}.

\subsection{Meier's coordinate-splitting group}\label{Meier}
We recall Meier's construction \cite{Me82}, following the discussion preceding \cite[Proposition~9.8]{IM22}.
Consider the group
\begin{equation*}
 K=\big\langle a,b,s,t \;\big|\;
 ta^2t^{-1}=a^3,\; sb^2s^{-1}=b^3,\;
 t=[b,sbs^{-1}],\; s=[a,tat^{-1}]\big\rangle.
\end{equation*}
The subgroups $\langle a,t\rangle$ and $\langle b,s\rangle$ are embedded copies of $\mathrm{BS}(2,3)$: $K$ is their amalgamated free product over a free group of rank two. In particular, $a$ has infinite order.

Identify $K$ with its diagonal copy in $K^\N$, and set
\begin{equation*}
 h=(a^n)_{n\geq1},\qquad \Lambda=\langle K,h\rangle\leqslant K^\N.
\end{equation*}
For sequences indexed by positive integers, consider the coordinate-splitting map $D:K^\N\to K^\N\times K^\N$ given by
\begin{equation*}
 D((x_n)_{n\geq1})=
 \bigl((x_{2n})_{n\geq1},(x_{2n-1})_{n\geq1}\bigr).
\end{equation*}
\begin{lemma}[\cite{Me82}]\label{lem:meier-splitting}
The restriction of $D$ to $\Lambda$ is an isomorphism $\Lambda \to \Lambda \times \Lambda$.
\end{lemma}
\begin{proof}
The map $D$ is injective. Since $D(g)=(g,g)$ for $g\in K$ and
$D(h)=(h^2,a^{-1}h^2)$, we have $D(\Lambda)\subseteq \Lambda \times \Lambda$.

To prove surjectivity, set $c=tat^{-1}\in K$, $k=tht^{-1}\in \Lambda$, and $w=c[k^{-1},a]c^{-1}$. The relation $ta^2t^{-1}=a^3$ gives
\[
 k_{2m}=a^{3m}\quad(m\geq 1),\qquad
 k_{2m+1}=a^{3m}c\quad(m\geq 0).
\]
Thus $w_{2m}=1$, whereas
$w_{2m+1}=c(c^{-1}aca^{-1})c^{-1}=[a,c]=s$. It follows that
$(1,s)=D(w)\in D(\Lambda)$. The normal closure of $s$ in $K$ is all of $K$: in the quotient by this normal closure, the defining relations successively force $b=1$, $t=1$, and $a=1$. Conjugating $(1,s)$ by elements $(g,g)$, with $g\in K$, yields $1\times K\subseteq D(\Lambda)$. The diagonal copy of $K$ then gives
$K\times 1\subseteq D(\Lambda)$ as well.

In particular, $q=(1,a)D(h)=(h^2,h^2) \in D(\Lambda)$. Since
$th^2t^{-1}=h^3$, we have
\begin{equation*}
 [(t,1),q]=(h,1),\qquad [(1,t),q]=(1,h).
\end{equation*}
Together with $K\times 1$ and $1\times K$, these elements generate
$\Lambda\times\Lambda$.
\end{proof}

\subsection{The ring construction}\label{square-ring}
Let $M=\vN(K)$, with canonical unitaries $(u_g)_{g\in K}\subset M$, and let $\mathcal A=\Aff(M)$ be the ring of closed, densely defined operators affiliated with $M$. Sums and products in this ring are understood as their closures. Via the canonical unitaries, we view $K$ as a subgroup of $\mathcal A^\times$ and $\Lambda$ as a subgroup of $(\mathcal A^\N)^\times$.
We continue to write $D:\mathcal A^\N\to\mathcal A^\N\times\mathcal A^\N$ for the coordinate-splitting map, which is a unital ring isomorphism.

Let $T=\Z[\Lambda]\subseteq\mathcal A^\N$ denote the unital subring generated by $\Lambda$. Every coordinate of an element of $T$ lies in $\Z[K]$. Composing the first coordinate map with the usual augmentation $\Z[K]\to\Z$ gives a homomorphism $\varepsilon:T\to\Z$. For any finite sum $\sum_g c_g g\in T$, we have $\varepsilon(\sum_g c_g g)=\sum_g c_g$, and the same value is obtained from every coordinate. Since $D(\Lambda)=\Lambda\times\Lambda$, we have
\[
 D(T)=\{(x,y)\in T\times T\mid\varepsilon(x)=\varepsilon(y)\}.
\]
Indeed, the generators of $D(T)$ have equal augmentations in both coordinates. Conversely, $D(T)$ contains $(1,1)$, $(g-1,0)$, and $(0,g-1)$ for every $g\in\Lambda$, and these generate all pairs with equal augmentations. In particular, $(1,0)\notin D(T)$, so $D(T)\neq T\times T$. We therefore enlarge $T$ as follows.

Since $a$ has infinite order, $u_a$ has no nonzero fixed vector in $\ell^2(K)$. Thus $u_a-1$ and its adjoint are injective. In particular,
$u_a-1$ has dense range, and its inverse $d=(u_a-1)^{-1}$ belongs to $\mathcal A$. Define
\[
 \delta =(d,d,\ldots)\in \mathcal A^\N,\qquad
 S=\Z[\Lambda,\delta]\subseteq \mathcal A^\N.
\]
Here $S$ is the unital subring generated by $\Lambda$ and $\delta$. Thus $S$ is generated as a unital ring by the finite set consisting of $a,b,s,t,h$, their inverses, and $\delta$. It is nonzero and has characteristic zero.
For the diagonal element $a\in\Lambda$, we have $(a-1)\delta=1$.

\begin{lemma}\label{lem:parity-ring}
$D$ restricts to a unital ring isomorphism $S\to S\times S$.
\end{lemma}
\begin{proof}


By Lemma~\ref{lem:meier-splitting}, we have $D(\Lambda)=\Lambda \times \Lambda$, while $D(\delta)=(\delta,\delta)$. Thus $B:=D(S)$ is a subring of $S\times S$.

Write $\alpha=(u_a,u_a,\ldots)\in \Lambda$, and let $1$ denote the identity sequence. The image $B$ contains $(\alpha,1)$ and $(\delta,\delta)$, so
\[
 \bigl((\alpha,1)-(1,1)\bigr)(\delta,\delta)
 =\bigl((\alpha-1)\delta,0\bigr)=(1,0).
\]
It also contains $(0,1)=(1,1)-(1,0)$. Multiplication by these idempotents shows that $B$ contains $(g,0)$ and $(0,g)$ for every $g\in \Lambda$, as well as $(\delta,0)$ and $(0,\delta)$. These elements generate $S\times0$ and $0\times S$ as rings with their respective identities. Hence $B=S\times S$.
\end{proof}

\subsection{The elementary group and its central quotient}

We first apply $\EL_3$ to the isomorphism in Lemma~\ref{lem:parity-ring}.

\begin{theorem}\label{(T) group iso to its square}
There exists an infinite finitely generated property~\textup{(T)} group $\tilde\Gamma$
that is isomorphic to its direct square.
\end{theorem}

\begin{proof}[Proof of Theorem~\ref{(T) group iso to its square}]
Let $S$ be the ring constructed above and set $\tilde\Gamma=\EL_3(S)$, as in \eqref{eq:sl3S}. Since $S$ is a finitely generated
unital ring, Theorem~\ref{thm.ejz} shows that $\tilde\Gamma$ has property~(T) and hence is finitely generated. The group $\tilde\Gamma$ is infinite, since $S$ has characteristic zero and the
elements $e_{12}(m\cdot 1_S)$, $m\in\mathbb Z$, are distinct. By
Lemmas~\ref{lem:parity-ring} and~\ref{lem:ELproduct}, we have
\[
 \tilde\Gamma=\EL_3(S) \cong\EL_3(S\times S)
   \cong \EL_3(S)\times \EL_3(S)\cong \tilde\Gamma\times\tilde\Gamma.\qedhere
\]
\end{proof}

In Section~\ref{sec:long-products}, the coefficient ring $R$ has a trivial group of central units. The ring $S$ constructed above has nontrivial central units, including the element corresponding to $(1,-1)$ under $S\cong S\times S$. To obtain an icc group here, we use the following group-theoretic criterion for central quotients.

\begin{lemma}\label{lem:square-icc}
Let $P$ be a nontrivial finitely generated group isomorphic to $P\times P$.
Then $P/Z(P)$ is infinite, icc, and isomorphic to its direct square.
\end{lemma}

\begin{proof}
For every finite group $F$, the set $\operatorname{Hom}(P,F)$ is finite because $P$ is finitely generated.
If there were a nontrivial homomorphism $P\to F$, composition with the
coordinate projections would give $n$ distinct homomorphisms $P^n\to F$
for every $n\geq 1$. Iterating the given isomorphism yields $P\cong P^n$ for every $n$, contradicting the finiteness of $\operatorname{Hom}(P,F)$. Hence $P$
has no nontrivial finite quotient. Its abelianization, being finitely
generated, is therefore trivial.

Set $Q=P/Z(P)$. If $xZ(P)\in Z(Q)$, then $g\mapsto[x,g]$ is a
homomorphism from $P$ to $Z(P)$. Since $P$ is perfect, this homomorphism
is trivial, so $x\in Z(P)$. Thus $Q$ has trivial center. It also has no
nontrivial finite quotient. As in the proof of Lemma~\ref{lem:icc},
the conjugation action on any finite conjugacy class of $Q$ is trivial.
Hence every element with a finite conjugacy class is central and therefore trivial, so $Q$ is icc. Moreover, $Q$ is nontrivial
because $P$ is nontrivial and perfect, and hence $Q$ is infinite.
Finally, any isomorphism $P\cong P\times P$ carries $Z(P)$ onto
$Z(P)\times Z(P)$ and induces an isomorphism $Q\cong Q\times Q$.
\end{proof}

\begin{proof}[Proof of Theorem~\ref{thm:direct-square}]
Let $\tilde\Gamma$ be the group provided by Theorem~\ref{(T) group iso to its square}.
It follows from Lemma~\ref{lem:square-icc} that
$\Gamma=\tilde\Gamma/Z(\tilde\Gamma)$ is a countably infinite icc
group isomorphic to its direct square. As a quotient of $\tilde\Gamma$,
it also has property~\textup{(T)}.
\end{proof}
\subsection{Consequences for group factors}

We conclude this section with two consequences of Theorem~\ref{thm:direct-square}.

\begin{corollary}\label{cor:family}
There exists a family $(M_i)_{i\in I}$ of pairwise nonisomorphic
property~\textup{(T)} $\mathrm{II}_1$ factors, with $|I|=2^{\aleph_0}$, such that for every
$i,j\in I$ there is a property~\textup{(T)} $\mathrm{II}_1$ factor $P_{ij}$
for which
\[
 M_i\cong M_j\bten P_{ij}.
\]
\end{corollary}

\begin{proof}
Let $\Gamma$ be the group from Theorem~\ref{thm:direct-square} and set $M=\vN(\Gamma)$.
By Theorem~\ref{thm:direct-square}, $M$ is a property~(T) $\mathrm{II}_1$ factor satisfying $M\cong M\bten M$.
For every $a,b>0$, we have
\begin{equation}\label{eq:product}
 M^a\bten M^b\cong(M\bten M)^{ab}\cong M^{ab},
\end{equation}
and $(M^a)^b\cong M^{ab}$. Thus, for $s,t>0$, we have $M^s\cong M^t$ precisely when
$s/t$ belongs to the fundamental group $\mathcal F(M)=\{r>0\mid M^r\cong M\}$. By \cite{Co80}, $\mathcal F(M)$ is countable.
Choose a set $\{t_i\mid i\in I\}$ of representatives for the cosets of
$\mathcal F(M)$ in the multiplicative group $\mathbb R_{>0}$.
Since each coset is countable, $|I|=2^{\aleph_0}$. Set $M_i=M^{t_i}$ and $P_{ij}=M^{t_i/t_j}$.
The choice of coset representatives makes the factors $(M_i)_{i\in I}$ pairwise
nonisomorphic. As property~(T) passes to amplifications, $M_i$ and $P_{ij}$ have property~(T), and \eqref{eq:product} gives the conclusion.
\end{proof}

\begin{corollary}\label{cor:nongroup-tensors}
Let $\Gamma$ be the group from Theorem~\ref{thm:direct-square}. For every integer $n\geq 2$, there exists a tensor product decomposition $\vN(\Gamma)\cong P_1\bten P_2\bten\cdots\bten P_n$ into $\mathrm{II}_1$ factors such that, for every nonempty proper subset $I\subsetneq\{1,\ldots,n\}$, the subproduct $\overline{\bigotimes}_{i\in I}P_i$ is not isomorphic to a group von Neumann algebra.
\end{corollary}

\begin{proof}
By Theorem~\ref{thm:direct-square}, $M=\vN(\Gamma)$ is a separable property~(T) $\mathrm{II}_1$ factor satisfying $M\cong M\bten M$. Then, for every integer $r\geq 1$, we have
\begin{equation}\label{eq:powers}
 M^{\bten r}\cong M.
\end{equation}
By \cite[Section~4]{Po07} (see also \cite[Theorem~10.7(3)]{Io11}), the set
\[
 \mathcal G(M)=
 \{s>0\mid M^s\cong\vN(\Lambda)\text{ for some countable discrete group }
       \Lambda\}
\]
is countable. 

Choose $t>1$ such that $t^k\notin\mathcal G(M)$ for every
$k\in\mathbb Z\setminus\{0\}$. This is possible since $\mathcal G(M)$ is countable and each map
$(0,\infty)\ni s\mapsto s^k$ is injective for $k\neq 0$, so only countably many values of $t$ are excluded.
Fix $n\geq 2$ and set
\begin{equation*}
 P_i=M^t\quad (1\leq i<n),\qquad P_n=M^{\,t^{-(n-1)}}.
\end{equation*}
The amplification formula and \eqref{eq:powers} give
\begin{align*}
 \overline{\bigotimes}_{i=1}^{n}P_i
 &\cong \underbrace{M^t\bten\cdots\bten M^t}_{n-1\text{ times}}
       \bten M^{t^{-(n-1)}}\\
 &\cong \bigl(M^{\bten n}\bigr)^{t^{n-1}\cdot t^{-(n-1)}}
  =M^{\bten n}\cong M.
\end{align*}

Now let $\varnothing\neq I\subsetneq\{1,\ldots,n\}$.
Applying the same argument to the factors indexed by $I$, we obtain
\[
 \overline{\bigotimes}_{i\in I}P_i\cong M^{\,t^{k(I)}},
 \qquad
 k(I)=
 \begin{cases}
    |I|,   & n\notin I,\\
    |I|-n, & n\in I.
 \end{cases}
\]
In the first case, $k(I)\geq 1$ because $I\neq\varnothing$.
In the second case, $k(I)\leq -1$ because $I$ is proper. In either case
$t^{k(I)}\notin\mathcal G(M)$, proving the assertion.
\end{proof}


\end{document}